\documentclass[11pt, a4paper]{article}
\usepackage[utf8]{inputenc}
\usepackage{bbm, bm}

\usepackage[margin = 1in]{geometry}
\usepackage{amsfonts,amsmath,amssymb,amsthm}
\usepackage{amsthm}
\usepackage{mathtools}
\usepackage{mathrsfs}
\usepackage{graphicx,subcaption}
\usepackage{booktabs}
\usepackage{tabularx}
\usepackage{lipsum}
\usepackage{hyperref}
\usepackage{multicol}
\hypersetup{
   colorlinks = true,
   citecolor = blue,
   urlcolor = teal,
   linkcolor = purple
}

\usepackage{mathrsfs}
\usepackage{multirow}
\usepackage[makeroom]{cancel}
\usepackage{tikz}
\usepackage{framed,color}
\definecolor{shadecolor}{rgb}{1,0.8,0.3}
\usepackage{fancybox}
\usepackage{caption}
\usepackage{algorithm}
\usepackage{algorithmic}
\usepackage{multicol}
\usepackage{aliascnt}
\usepackage{setspace}
\usepackage{longtable}
\allowdisplaybreaks
\usepackage{comment}

\usetikzlibrary{decorations.markings,arrows}

\newcommand{\ind}{\mathbf{1}}

\allowdisplaybreaks

\title{\textbf{Some Results on Adaptive Sequential Testing Rule on Composite Hypotheses}}

\date{}
\vspace{5mm}
\usepackage{authblk}

\author[]{Sampurna Kundu\footnote{Corresponding Author. \href{sampurna.kundu58@gmail.com}{sampurna.kundu58@gmail.com}}}
\author[]{Jayant Jha\footnote{\href{jayantjha@gmail.com}{jayantjha@gmail.com}}}
\author[]{Subir Kumar Bhandari\footnote{\href{subirkumar.bhandari@gmail.com}{subirkumar.bhandari@gmail.com}}}
\affil{\footnotesize Interdisciplinary Statistical Research Unit, Indian Statistical Institute, Kolkata, India}

\usepackage{natbib}
\setcitestyle{authoryear, open={(},close={)}}

\begin{document}

\maketitle
%\vspace{3mm}
\theoremstyle{definition}
\newtheorem{axiom}{Axiom}
\newtheorem{remark}{Remark}
\newtheorem{corollary}{Corollary}[section]
\newtheorem{claim}[axiom]{Claim}
\newtheorem{theorem}{Theorem}[section]
\newtheorem{lemma}{Lemma}[section]
\newtheorem{test}{Test Procedure}
\newtheorem{proposition}{Proposition}
\newtheorem{assumption}[theorem]{Assumption}
\newtheorem{result}{Result}[section]

\newaliascnt{lemmaa}{theorem}
\newtheorem{lemmaa}[lemmaa]{Theorem}
\aliascntresetthe{lemmaa}
\providecommand*{\lemmaautorefname}{Lemma}
\providecommand*{\corollaryautorefname}{Corollary}
\providecommand*{\testautorefname}{Test Procedure}
\providecommand*{\theoremautorefname}{Theorem}
\providecommand*{\propositionautorefname}{Proposition}
\providecommand*{\remarkautorefname}{Remark}

% Required for notation
\providecommand{\Unmax}{\bar{U}_{n_{max}}}

% \documentclass[times,sort&compress,3p]{elsarticle}
% \journal{Journal of Multivariate Analysis}
% \usepackage[labelfont=bf]{caption}
% \renewcommand{\figurename}{Fig.}

%\usepackage{amsmath,amsfonts,amssymb,amstheorem,booktabs,color,epsfig,graphicx,url}
% \hyperef was included in the above line. i have changed it in line 22.

\theoremstyle{plain}% Theorem-like structures provided by amstheorem.sty
\newtheorem{exa}{Example}
\newtheorem{rem}{Remark}

\theoremstyle{definition}
\newtheorem{definition}{Definition}
\newtheorem{example}{Example}

\begin{abstract}
We address adaptive sequential testing procedures for comparing two populations under composite hypotheses, with particular emphasis on ethical allocation in sequential experimentation. In such problems, sampling decisions influence both inferential accuracy and cumulative exposure to inferior treatments, creating a trade-off between statistical efficiency and ethical responsibility. Focusing on permutation-invariant adaptive rules, we exhibit that when both population parameters are unknown, a logarithmic lower bound is obtained, implying that the expected number of inferior allocations must grow at least at the rate $O(\log n)$ as the total sample size increases, irrespective of the specific allocation mechanism or stopping criterion employed. We then elucidate how this limitation can be avoided when auxiliary structural information is available through a known threshold governing the relative ordering of the competing population means. Under such partial information, we construct an adaptive allocation rule augmented by a sequential testing procedure that achieves a finite expected number of inferior allocations with uniformly bounded moments. Furthermore, the resulting procedure preserves asymptotic efficiency comparable to that of the Sequential Probability Ratio Test. Collectively, these insights clarify the transition between regimes in which ethical efficiency is inherently constrained and those in which it becomes attainable within adaptive sequential experimentation.
\end{abstract}

% \begin{keyword}




\section{Introduction} \label{P3:Section 1}

Many statistical problems are not resolved at a predetermined time, but instead unfold gradually as evidence accumulates and decisions must be taken along the way. Sequential methods arise naturally in such settings, where learning and acting proceed simultaneously, and each additional observation contributes to the evolving evidential record. Classical sequential analysis, developed by \citet{Wald1947} and \citet{WaldWolfitz1948}, established optimal stopping rule as a linchpin of statistical decision-making and culminated in the Sequential Probability Ratio Test ($\mathrm{SPRT}$), which remains the bedrock of sequential hypothesis testing under simple alternatives. Although mathematically compelling, these classical procedures are primarily concerned with when to stop sampling rather than how observations should be allocated across competing treatments. Consequently, they are largely agnostic to ethical and operational considerations that arise in applications such as clinical trials (\citealp{LiJeskeKlein2012, MartensLogan2024}), reliability testing (\citealp{RasayAlinezhad2022, JainandJain1994}), and industrial quality control (\citealp{Teohetal2022, LiNenes2024}), where continued exposure to an inferior treatment is often undesirable.

A systematic refinement of Wald’s sequential theory, including its extension beyond simple hypotheses and a careful examination of operating characteristics under composite alternatives, was later provided by \citet{Siegmund1985}. Parallel to these developments in sequential testing, a distinct line of research emerged on the sequential design of experiments, initiated by \citet{Robbins1952}, which emphasized that in multi-population problems the choice of which population to sample should itself depend on information accumulated thus far. This viewpoint laid the foundation for adaptive and response-adaptive allocation procedures, particularly in clinical trial settings where ethical considerations motivate preferential assignment to superior treatments, as reflected in the play-the-winner rule of \citet{Zelen1969} and its randomized variants studied by \citet{WeiDurham1978}. A rigorous asymptotic theory of adaptive allocation was subsequently developed by \citet{LaiRobbins1985}, with broader methodological perspectives spanning bandit problems, response-adaptive randomization, and sequential testing (\citealp{BerryFristedt1985, IvanovaRosenberger2000, Rosenbergeretal2001, FriedmanFurbergDeMets2010}). Comprehensive treatments of these ideas are provided in the monographs of \citet{HuRosenberger2006} and \citet{JennisonTurnbull2000}.

In such adaptive sequential designs, allocation and inference are intrinsically intertwined. The same data inform both the terminal decision and the future sampling path. These couple learning with action and rendering the analysis of operating characteristics—such as error probabilities, average sample number ($\mathrm{ASN}$), and cumulative exposure to inferior treatments—substantially more delicate. Let $N_{1,n}$ denote the total number of allocations to the inferior population up to stage $n$. From an ethical perspective, a central objective of adaptive experimentation is to regulate the growth of $\mathbb{E}(N_{1,n})$ while maintaining valid statistical inference.

In parallel, a growing body of work has examined adaptive allocation from an explicitly ethical and design-oriented perspective, particularly in the context of clinical trials and complex experimental settings. The monograph of \citet{BiswasBandyopadhyayBhattacharya2008} provides a comprehensive treatment of response-adaptive designs in Phase III clinical trials. More recent contributions have further enriched this literature by proposing adaptive rules that incorporate additional structural features, including covariate information, ordinal and multi-level responses, crossover and multi-treatment designs, robustness to misclassification, and adaptive interim decision-making (\citealp{BiswasBhattacharyaDasS2020, BandyopadhyayMukherjeeBiswas2020, DasSBhattacharyaBiswas2023, DasR2024, DasS2024}). These studies underscore the practical relevance of ethical allocation criteria, while simultaneously highlighting the increasing complexity of modern adaptive designs. Despite these methodological advances, a precise theoretical understanding of the fundamental limits governing inferior-treatment allocation—particularly under composite hypotheses—remains largely unresolved, thereby motivating the present investigation.

For testing problems involving two competing populations, \citet{BhandariSengupta1994} and \citet{BhandariAli1994} established foundational results on least favorable configurations, asymptotic efficiency, and minimax properties of selection and testing procedures. Closely related developments for adaptive testing under composite hypotheses were later explored in \citet{Bhandari2009}, where likelihood ratio–driven rules were shown to reduce allocations to the inferior treatment to the order of $\log n$ while maintaining consistency. These works clarified that permutation invariance and likelihood-based decision rules are not merely technical conveniences, but rather structural principles underpinning optimal adaptive designs.

Our own contributions build directly on this line of research. In \citet{KunduJhaBhandari2025}, we investigated the properties of a known adaptive sequential procedure under composite hypotheses, with particular emphasis on its allocation behavior, stopping characteristics, and asymptotic performance. That work provided a rigorous analysis of the expected number of allocations to the inferior treatment under general parameter configurations, thereby clarifying the operating behavior of the procedure beyond idealized settings.

In a subsequent preprint \citet{KunduJhaBhandari2026arxiv}, this investigation was extended through the development of a likelihood ratio–driven adaptive sequential procedure for the two-sample testing problem under simple hypotheses, in which sampling decisions are guided by cumulative log-likelihood comparisons. That study derived an explicit large-sample analytical expression for the expected number of allocations to the inferior treatment and established that this quantity is a finite random variable with all moments finite, thereby providing a quantifiable measure of ethical efficiency. It was further shown that the proposed adaptive rule retains asymptotic efficiency comparable to that of the $\mathrm{SPRT}$ in terms of $\mathrm{ASN}$.

The present paper departs from this well-understood paradigm by addressing adaptive sequential testing under composite hypotheses with unknown parameters. Despite its clear practical relevance, this setting remains comparatively underdeveloped (\citealp{Lai2001}). The transition from simple to composite hypotheses is not a routine generalization: parameter uncertainty fundamentally alters the information structure of the problem. An adaptive rule must now simultaneously learn unknown parameters and discriminate between competing populations—objectives that may be inherently at odds.

A key theoretical contribution of this paper is a sharp impossibility result that crystallizes this tension. Motivated by classical principles of symmetry and fairness in hypothesis testing, we restrict attention to permutation-invariant adaptive rules, a structural assumption that has long played a central role in optimal testing theory (\citealp{Hoeffding1952, LehmannRomano2005}). Within this framework, we prove that when both population parameters are completely unknown, no adaptive sequential testing rule can prevent the expected number of allocations to the inferior treatment from diverging. More precisely, we establish a universal logarithmic lower bound of the form $\mathbb{E}(N_{1,n}) \ge c \log n$ as $n \to \infty$, for some constant $c > 0$. This result demonstrates that the logarithmic accumulation of inferior allocations is structural rather than procedural and cannot be eliminated through alternative initialization schemes, stopping rules, or design artifacts.

This finding stands in deliberate contrast to earlier positive results obtained under simple hypotheses and stronger information structures (\citealp{KunduJhaBhandari2026arxiv}). In composite hypotheses setting, \cite{KunduJhaBhandari2025} found finiteness of inferior allocations may hold on subsets of the sample space corresponding to correct early inference. Here, in this paper, our analysis shows that such finiteness cannot persist in expectation once the entire sample space is considered. Rare but unavoidable sample paths, driven by early stochastic fluctuations, induce persistent misallocation in the absence of additional information.

An additional contribution in this paper identifies precisely how this impossibility can be overcome. When partial structural information about the parameter space is available—specifically, when a known interior reference point separates the two population means—we construct an adaptive allocation rule coupled with a sequential testing procedure that achieves a finite expected number of inferior allocations, with uniformly bounded moments. Importantly, this ethical gain does not compromise statistical efficiency: the resulting procedure remains asymptotically comparable to the $\mathrm{SPRT}$. We further derive sharp approximations for the finite bound, revealing explicit dependence solely on the separation between the true parameters and the known reference value.

Synthesizing the foregoing observations, these results expose a precise phase transition between fully composite and partially informed regimes. They delineate, in a pernickety manner, the boundary between impossibility and attainability of ethical efficiency in adaptive sequential experimentation. By unifying classical sequential analysis with modern adaptive allocation theory, and by extending earlier results for simple hypotheses, the present work provides a principled foundation for the design of ethically constrained and statistically optimal adaptive experiments.

We conclude the Introduction by outlining the organization of the paper. Section \ref{P3:Section 2} introduces the preliminaries and the adaptive allocation framework. Section \ref{P3:Section 3} explicates the main theoretical result. Section \ref{P3:Section 4} explores settings in which additional structural information is available and develops adaptive procedures that lead to finite inferior allocations. Section \ref{P3:Section 5} assesses numerical studies illustrating the theoretical findings across representative parameter configurations. Finally, Section \ref{P3:Section 6} concludes the paper with a summary of the main insights and possible directions for future research.

\section{Preliminaries} \label{P3:Section 2}

Let $\mathcal{X}=\{X_{1},X_{2},X_{3},\ldots\}$ and 
$\mathcal{Y}=\{Y_{1},Y_{2},Y_{3},\ldots\}$ be two independent data streams, where $X_i \stackrel{\text{i.i.d.}}{\sim} \operatorname{N}(\theta_{0},\sigma_{0}^{2})$ and $Y_i \stackrel{\text{i.i.d.}}{\sim} \operatorname{N}(\theta_{1},\sigma_{1}^{2})$. We refer to $\mathcal{X}$ and $\mathcal{Y}$ as population $0$ and population $1$, respectively. The population with the larger mean is regarded as superior. We develop the results under the assumption that $\sigma_{0}^{2}$ and $\sigma_{1}^{2}$ are known. When the variances are unknown but equal (i.e., $\sigma_{0}^{2}=\sigma_{1}^{2}$), the analysis proceeds in a similar manner.

\begin{remark} \label{P3:Remark 1}
    Without loss of generality, we restrict attention to the case $\theta_{0}>\theta_{1}$ with unit variances i.e., $\sigma_{0}^{2}=\sigma_{1}^{2}=1$.
\end{remark}

\subsection{Adaptive Sequential Rule} \label{P3:Section 2.1}

We start by drawing one sample from each of $\mathcal{X}$ and $\mathcal{Y}$. At step $n$, suppose that $N_{0,n}$ and $N_{1,n}$ observations have been obtained from $\mathcal{X}$ and $\mathcal{Y}$ respectively, with $N_{0,n}+N_{1,n}=n$. Let $\bar{X}_n$ and $\bar{Y}_n$ denote the corresponding sample means based on $N_{0,n}$ and $N_{1,n}$ observations, respectively. Let us define the following:
\[
n_{\max} := \max\{N_{0,n},N_{1,n}\}
\quad \text{and} \quad
n_{\min} := \min\{N_{0,n},N_{1,n}\}.
\]
If $N_{0,n}=N_{1,n}$, the roles of $n_{\max}$ and $n_{\min}$ are assigned randomly, each with probability $\frac{1}{2}$.

\subsection{Allocation Rule} \label{P3:Section 2.2}

We adopt the following allocation rule:
\begin{enumerate}
\item[(i)] If $\bar{X}_n > \bar{Y}_n$, at the $(n+1)$-th step, one more sample is drawn from population $\mathcal{X}$.

\item[(ii)] If $\bar{X}_n < \bar{Y}_n$, at the $(n+1)$-th step, one more sample is drawn from population $\mathcal{Y}$.

\item[(iii)] If $\bar{X}_n = \bar{Y}_n$, at the $(n+1)$-th step, one sample is drawn from either population $\mathcal{X}$ or $\mathcal{Y}$ with probability $\frac{1}{2}$ each.
\end{enumerate}

\medskip

At step $n$, conditioned on $(N_{0,n}, N_{1,n})$, the sample means $\bar{X}_n$ and $\bar{Y}_n$ are complete sufficient statistics for $\theta_{0}$ and $\theta_{1}$, respectively. Consequently, $\bar{X}_n - \bar{Y}_n$ is the UMVUE of $\theta_{0} - \theta_{1}$ \citep{LehmannCasella2006}. Moreover, at step $n$,
\[
\frac{(\bar{X}_n - \bar{Y}_n) - (\theta_{0} - \theta_{1})}
{\sqrt{\frac{\sigma_{0}^{2}}{N_{0,n}} + \frac{\sigma_{1}^{2}}{N_{1,n}}}}
\sim \operatorname{N}(0,1).
\]

We consider the hypotheses $H_0:\ \theta_0 > \theta_1$ vs $H_1:\ \theta_0 < \theta_1$. At step $n$, test statistic based on the complete sufficient statistics is $\bar{X}_n - \bar{Y}_n$.

Let $\alpha = \mathbb{P}(\text{Type I error})$ and $\beta = \mathbb{P}(\text{Type II error})$. For permutation-invariant (i.e., symmetric) tests, we have $\alpha = \beta$. At step $n$, the corresponding test based on $\bar{X}_n - \bar{Y}_n$, accepts $H_0$, if $\bar{X}_n > \bar{Y}_n$ with probability $1$ and if $\bar{X}_n = \bar{Y}_n$ with probability $\frac{1}{2}$, and rejects $H_0$ otherwise. Conditioned on $(N_{0,n}, N_{1,n})$, this test is uniformly most powerful among all symmetric tests and minimizes the expected error probability.

\begin{result} \label{P3:Result 2.1}
    In \citet{Bhandari2009}, it is shown that when the procedure is started with an initial sample size from each population of $O(\log n)$, and the allocation rule of Section \ref{P3:Section 2.2} is employed, the ratio $\frac{\mathbb{E}(N_{1,n})}{\log(n)}$ converges to a positive constant.
\end{result}

\begin{remark} \label{P3:Remark 2}
    In \citet{Bhandari2009}, the procedure is started with an initial sample from each population of $O(\log n)$. In the next theorem, we show that $\mathbb{E}(N_{1,n})$ is of $O(\log n)$ is essential, irrespective of the choice of the initial sample size. Although our earlier work \citep{KunduJhaBhandari2025} demonstrates that the number of allocations to the inferior treatment remains finite on a proper subset of the whole sample space (corresponding to correct inference), the overall expected number of inferior allocations diverges to infinity.
\end{remark}

\section{General Result on Composite Hypotheses} \label{P3:Section 3}

Under the notations and assumptions given in Section \ref{P3:Section 2}, we have the following theorem:

\begin{theorem} \label{P3:Theorem 3.1}
    Among all permutation-invariant adaptive sequential testing rules, if $N_{1,n}$ denotes the number of applications of the less effective treatment, then $$\liminf\limits_{n \to \infty} \frac{\mathbb{E}(N_{1, n})}{\log (n)} \geq c \text{, for some positive constant } c.$$
\end{theorem}

\begin{proof}
    Let $\mathrm{PICS}(N_{0,m}, N_{1,m})$ denote the probability of incorrect selection of a particular symmetric test, when $N_{0,m}$ and $N_{1,m}$ are observed at step $m$.
    \begin{align*}
        \mathbb{E}(N_{1,n}) &= \sum_{m=2}^{n} \mathbb{E} \left[\mathrm{PICS}(N_{0,m}, N_{1,m})\right] \\\notag
        &\geq \sum_{m=2}^{n} \mathbb{E} \left[\mathrm{PICS}^*(N_{0,m}, N_{1,m})\right] \text{, }
    \end{align*}
    where $\mathrm{PICS}^*(N_{0,m}, N_{1,m})$ denotes $\mathrm{PICS}$ of $\mathrm{UMP}$ test based on $\bar{X}_m - \bar{Y}_m$, when $N_{0,m}$ and $N_{1,m}$ are observed at step $m$.
    
    Now, $\mathrm{PICS}^*(N_{0,m}, N_{1,m}) \geq \mathrm{PICS}^*(N_{0,n}, N_{1,n})$, $\forall$ $m = 1, 2, \ldots, n$.

    This is because $N_{0,n} \geq N_{0,m}$ and $N_{1,n} \geq N_{1,m}$, $\forall$ $m = 1, 2, \ldots, n$ and the $\mathrm{UMP}$ permutation-invariant test yields the minimum $\mathrm{PICS} = \mathrm{PICS}^*$. So,
    \begin{equation} \label{P3:Equation 1}
        \mathbb{E}(N_{1, n}) \geq n \cdot \mathbb{E}\left[\mathrm{PICS}^*(N_{0,n}, N_{1,n})\right].
    \end{equation}
    Now,
    \begin{align*}
        \mathrm{PICS}^*(N_{0,n}, N_{1,n})
        &= \mathbb{P}\!\left( \bar{X}_n - \bar{Y}_n < 0 \right)  \\
        &= \Phi\!\left(- \frac{\theta_0 - \theta_1}{\sqrt{\frac{\sigma_0^2}{N_{0,n}} + \frac{\sigma_1^2}{N_{1,n}}}}\right) \\
        &\approx \left(\frac{\sqrt{\frac{\sigma_0^2}{N_{0,n}} + \frac{\sigma_1^2}{N_{1,n}}}}{\theta_0 - \theta_1}\right) \phi\!\left(\frac{\theta_0 - \theta_1}{\sqrt{\frac{\sigma_0^2}{N_{0,n}} + \frac{\sigma_1^2}{N_{1,n}}}}\right) \quad \text{[by Mills' ratio]} \\
        &\approx \frac{c_1}{\sqrt{N_{1,n}}} \, e^{-c_2N_{1,n}}.
    \end{align*}
    Hence, from \eqref{P3:Equation 1}, we obtain,
    \begin{align}
        \mathbb{E}(N_{1,n})
        &\ge n c_1 \mathbb{E}\!\left[\frac{e^{-c_2 N_{1,n}}}{\sqrt{N_{1,n}}}\right] \nonumber\\
        \Rightarrow \quad
        \log \mathbb{E}(N_{1,n}) &\ge \log n + \log c_1 - c_2 \mathbb{E}(N_{1,n}) - \tfrac12 \log \mathbb{E}(N_{1,n}) \label{P3:Equation 2} \\
        \Rightarrow \quad \hspace{0.51cm}
        \frac{\mathbb{E}(N_{1,n})}{\log n}
        &\ge c \text{, for some positive constant } c. \nonumber
    \end{align}
\end{proof}

\begin{remark} \label{P3:Remark 3}
    In \eqref{P3:Equation 2}, Jensen's Inequality is applicable because $f(t) = \frac{e^{-ct}}{\sqrt{t}}$ is convex on $t \in (0, \infty)$.
\end{remark}

% \begin{remark}
%     We have stated in Remark \ref{Remark 2} that $N_{1,n}$ remains finite on a major proper subset of the sample space and on the complement of the subset, $N_{1,n}$ tends to infinite. This is because $\mathds{1}_{\bar{X}_n > \bar{Y}_n}$ are highly correlated for different values of $n$.
% \end{remark}

\begin{remark} \label{P3:Remark 4}
    We have stated in Remark \ref{P3:Remark 2} that $N_{1,n}$ remains finite on a major proper subset of the sample space, while on its complement of the subset, $N_{1,n}$ tends to infinity. This occurs because the indicators $\ind\{\bar{X}_n > \bar{Y}_n\}$ are highly correlated for different values of $n$.
\end{remark}

\section{Results with Partial Knowledge of Hypotheses} \label{P3:Section 4}

% In preprint \cite{Kundu2025arxiv}, we consider when the set of the parameters are known but not known which corresponds to $\mathcal{X}$ or which corresponds to $\mathcal{Y}$, it was shown that $\mathbb{E}(N_{1,n})$ tends to a finite positive constant. But in the paper, both the hypotheses are simple.

In the preprint \cite{KunduJhaBhandari2026arxiv}, we consider the setting where the set of parameter values is known, but it is not known which parameter corresponds to $\mathcal{X}$ and which corresponds to $\mathcal{Y}$. It is shown there that $\mathbb{E}(N_{1,n})$ tends to a finite positive constant. However, in that paper, both the hypotheses are simple.

% We have shown in \autoref{Theorem 3.1} in Section \ref{Section 3} that if both the parameters are unknown and hypotheses are composite, then $\frac{\mathbb{E}(N_{1,n})}{\log n} \geq c$, for some positive constant $c$. In fact, procedure of \cite{Bhandari2009} started with an initial sample size $\log N$ for each population where $N$ is the total sample number and with this they have shown $\frac{\mathbb{E}(N_{1,N})}{\log N} \rightarrow c$ for some positive constant $c$.

In Theorem \ref{P3:Theorem 3.1}, we show that when both the parameters are unknown and the hypotheses are composite, then $\frac{\mathbb{E}(N_{1,n})}{\log n} \geq c$, for some positive constant $c$. In fact, the procedure of \cite{Bhandari2009} commences with an initial sample size of $O(\log N)$ from each population, where $N$ denotes the total sample size, and under this scheme they establish that $\frac{\mathbb{E}(N_{1,N})}{\log N} \to c$, for some positive constant $c$.

% In this section, we consider partial knowledge about the set of parameters and prove different results.

In this section, we consider partial knowledge of the parameter set and derive corresponding results under this framework.

% In context of Section \ref{Section 2}, one observes that $n_{max} \geq \frac{n}{2}$. At step $n$, we consider $U_{1}, U_{2}, \ldots, U_{n_{max}}$ i.i.d. sample where $U_i$ ($X_i$ or $Y_i$) corresponds to $n_{max}$.

In the context of Section \ref{P3:Section 2}, we observe that $n_{\max} \geq \frac{n}{2}$. At step $n$, we consider an i.i.d. sample $U_{1}, U_{2}, \ldots, U_{n_{\max}}$, where each $U_i$ (either $X_i$ or $Y_i$) corresponds to the population attaining $n_{\max}$.

\begin{remark} \label{P3:Remark 5}
    Without loss of generality, in the following theorem, we assume that the variances of both populations are unity, i.e., $\sigma_{0}^{2} = \sigma_{1}^{2} = 1$. We also assume that $\theta_0 > \theta_1$.
\end{remark}

% \begin{theorem} \label{Theorem 4.1}
%     If some $\theta^*$ is known, such that $\theta_1 < \theta^* < \theta_0$, then we can make an allocation rule and corresponding stopping rule such that $\, \mathbb{E}(N_{1,n})$ tends to a finite constant and also the rule leads to an efficient procedure.
% \end{theorem}

\begin{theorem} \label{P3:Theorem 4.1}
    If a value $\theta^*$ is known, such that $\theta_1 < \theta^* < \theta_0$, then there exists an allocation rule and a corresponding stopping rule for which $\mathbb{E}(N_{1,n})$ converges to a finite constant, and the resulting procedure is efficient.
\end{theorem}

\begin{remark} \label{P3:Remark 6}
    We describe the allocation rule and the stopping rule in the proof of Theorem \ref{P3:Theorem 4.1}. This is similar to the rule described in preprint \cite{KunduJhaBhandari2026arxiv}.
\end{remark}

\subsection*{Proof of Theorem \ref{P3:Theorem 4.1}}

    For $U_{1}, U_{2}, \ldots, U_{n_{max}}$ described above, let us define $\Unmax := \frac{1}{n_{max}} \sum_{i=1}^{n_{max}} U_i$.

    \subsubsection*{Allocation Rule}
    
    We adopt the following allocation rule:
    \begin{itemize}
        \item If $\Unmax > \theta^*$, we allocate one sample to $n_{max}$-population.
        \item If $\Unmax < \theta^*$, we allocate one sample to $n_{min}$-population.
    \end{itemize}
    (We assumed the distributions are continuous; hence we can omit the case $\Unmax = \theta^*$.)

    \subsubsection*{Probability of Incorrect Allocation at step $n$}

    Let $\mathbb{PI}_n$ denotes the probability of incorrect allocation in this context at step $n$. Then,
    \begin{align*}
        \mathbb{PI}_n
        &=
        \begin{cases}
            \Phi\!\left(\sqrt{n_x}(\theta^* - \theta_0)\right), & \text{if } U \sim X, \\[8pt]
            \Phi\!\left(-\sqrt{n_y}(\theta^* - \theta_1)\right), & \text{if } U \sim Y.
        \end{cases}
    \end{align*}
    Here, $n_x = N_{0,n}$ and $n_y = N_{1,n}$.

    \subsubsection*{Expected Number of Allocations to the Less Effective Treatment}

    The expected number of allocations to the less effective treatment is
    \begin{align}
        \mathbb{E}\left(N_{1,n}\right)
        & = \sum_{m=2}^{n} \mathbb{PI}_m \nonumber\\
        & \approx \sum_{i = 1}^{n_x} \Phi\!\left(\sqrt{i}(\theta^* - \theta_0)\right) + \sum_{j = 1}^{n_y} \Phi\!\left(-\sqrt{j}(\theta^* - \theta_1)\right) \nonumber\\
        & \leq \sum_{i = 1}^{\infty} \Phi\!\left(\sqrt{i}(\theta^* - \theta_0)\right) + \sum_{j = 1}^{\infty} \Phi\!\left(-\sqrt{j}(\theta^* - \theta_1)\right) < \infty. \label{P3:Equation 3}
    \end{align}
    Thus, $\lim\limits_{n \to \infty} \mathbb{E}(N_{1,n}) < \infty$.

    With $n_x = N_{0,n}$ and $n_y = N_{1,n}$ moderately large, the expression of the expected number of allocations to the less effective treatment can be given by the following lemma.

    \begin{lemma}[Expression for the expected number of inferior allocations]
    \label{P3:Lemma 4.1}
    For large $n$, the expected number of allocations to the less effective treatment under the proposed adaptive rule (and with the assumptions given in Section \ref{P3:Section 2}) is given by, \[
    \mathbb{E}(N_{1,n}) \approx
    \frac{1}{2}\!\left(
    \frac{1}{(\theta^* - \theta_0)^{2}}
    +
    \frac{1}{(\theta^* - \theta_1)^{2}}
    \right).
    \]
    As $N_{1,n}$ is the sum of independent Bernoulli variables, it follows that all the moments of $N_{1,n}$ are bounded.
    \end{lemma}

    \begin{proof}
        Starting from the preceding summation \eqref{P3:Equation 3} and applying the normal approximation to the tail probabilities,
        \begin{align*}
            \mathbb{E}\left(N_{1,n}\right)
            & \approx \sum_{i = 1}^{\infty} \Phi\!\left(\sqrt{i}(\theta^* - \theta_0)\right) + \sum_{j = 1}^{\infty} \Phi\!\left(-\sqrt{j}(\theta^* - \theta_1)\right) \\\notag
            & \approx \int_{-\infty}^{0} \Phi\!\left(\sqrt{-t}(\theta^* - \theta_0)\right) \,dt + \int_{-\infty}^{0} \Phi\!\left(-\sqrt{-t}(\theta^* - \theta_1)\right) \,dt \\\notag
            & = \frac{1}{2}\!\left(\frac{1}{(\theta^* - \theta_0)^{2}} + \frac{1}{(\theta^* - \theta_1)^{2}}\right) \quad \text{[using integration by parts],}
        \end{align*}
        where $N_{0,n}$ and $N_{1,n}$ are moderately large.
        
        This quantity is finite and represents the approximate number of allocations of the less effective treatment for large $n$.
        
        Since $\sum_{m=2}^{\infty} \mathbb{PI}_m < \infty$, the moment generating function of $N_{1,n}$ is finite in a finite domain, and bounded by a constant function not depending on $n$. Thus, all moments of $N_{1,n}$ are uniformly bounded.
    \end{proof}

    \subsubsection*{Stopping Rule}

    We perform the $\mathrm{SPRT}$ with $U_{1}, U_{2}, \ldots$ to test the hypotheses $K_0 : \mathbb{E}(U_i) = \theta_{max}$ vs $K_1 : \mathbb{E}(U_i) = \theta_{min}$, where $U_i$ corresponds to the data stream for $n_{max}$.
    
    Here, $\theta_{max} = \max \{\theta_0, \theta_1\}$ and $\theta_{min} = \min \{\theta_0, \theta_1\}$. Under $H_0$, if $K_0$ is accepted with $n_{max}$ from $\mathcal{X}$, we obtain a correct selection.

    In summary, at each step $n$, we observe $U_{1}, U_{2}, \ldots, U_{n_{max}}$, determine the population to which the next treatment is allocated, and update the sequence to $U_{1}, U_{2}, \ldots, U_{n_{max}+1}$. Thus, we continue adaptively to get $U$-data stream until the $\mathrm{SPRT}$ between $K_0$ and $K_1$ stops. Hence, the $\mathrm{PICS}$ of the adaptive rule coincides with that of the corresponding $\mathrm{SPRT}$.

    Note that, the Normal distribution family with fixed variance possesses the monotone likelihood ratio family property in the mean parameter.
    
    Thus, the likelihood ratio is a monotone function of $\Unmax$ and we get the following stopping rule depending on $\Unmax$, with cutoff point $A$ such that $-\infty < A < \infty$.
    \begin{itemize}
        \item We continue adaptive sampling if $-A < \sum_{i=1}^{n_{max}} U_i < A$.
        \item We stop adaptive sampling in favour of $K_0$ if $\sum_{i=1}^{n_{max}} U_i \geq A$.
        \item We stop adaptive sampling in favour of $K_1$ if $\sum_{i=1}^{n_{max}} U_i \leq -A$.
    \end{itemize}

    Here, $A$ is a fixed cut-off point. The error probabilities $\alpha = \mathbb{P}(\text{Type I error}) = \mathrm{PICS}_I$ and $\beta = \mathbb{P}(\text{Type II error}) = \mathrm{PICS}_{II}$, depend on $A$, $\theta_{max}$ and $\theta_{min}$. The stopping rule itself does not depend on the parameters $\theta_{max}$ and $\theta_{min}$ (\citealp{Rao1973}).

    For the purpose of implementation and numerical evaluation, we subsequently restrict attention to symmetric mean configurations satisfying $\theta_0+\theta_1=0$. This centering ensures that the $\mathrm{SPRT}$ stopping boundaries remain parameter–free and hence operationally viable; otherwise, the boundaries would explicitly depend on unknown mean parameters, rendering the stopping criterion impractical.
    
    Let $\mathrm{ASN}$ denote the average sample number of the proposed adaptive rule when coupled with the $\mathrm{SPRT}$ stopping rule above, and let $\mathrm{ASN}_{K_0}$ and $\mathrm{ASN}_{K_1}$ denote the corresponding $\mathrm{ASN}$s under $K_0$ and $K_1$, respectively.

    Now, if we perform a similar $\mathrm{SPRT}$ with the $X$-data stream (or $Y$-data stream) instead of the $U$-data stream for the hypotheses $K^\prime_0: \theta = \theta_{max}$ Vs $K^\prime_1: \theta = \theta_{min}$, we get similar expressions for $\log(\mathrm{PICS}_{II})$ and $\log(\mathrm{PICS}_I)$. The only difference lies in the $\mathrm{ASN}$. In that case, the resulting $\mathrm{ASN}_{K^\prime_0}$ and $\mathrm{ASN}_{K^\prime_1}$ are given by,
    \begin{equation} \label{P3:Equation 4}
        \begin{aligned}
            \mathrm{ASN}_{K^\prime_0} \approx \mathrm{ASN}_{K_0} + N_1^*\\
            \mathrm{ASN}_{K^\prime_1} \approx \mathrm{ASN}_{K_1} + N_1^*
        \end{aligned}
    \end{equation}    
    where, $N_1^* = \lim \limits_{n \to \infty} \mathbb{E}(N_{1,n}) < \infty$.

    Thus, $\frac{\mathrm{ASN}_{K^\prime_0}}{\mathrm{ASN}_{K_0}}$ and $\frac{\mathrm{ASN}_{K^\prime_1}}{\mathrm{ASN}_{K_1}}$ both tend to $1$, as $\alpha$ and $\beta$ both tend to $0$, i.e., $A \rightarrow \infty$.

    This completes the proof of Theorem \ref{P3:Theorem 4.1}.

\begin{theorem} \label{P3:Theorem 4.2}
    If $\theta_{max}$ is known and $\theta_{min}$ is unknown, then there exists an allocation rule such that $\mathbb{E}(N_{1,n})$ tends to a finite constant, and the rule also leads to an efficient procedure.
\end{theorem}

\begin{proof}
    Consider $\theta^*$ in Theorem \ref{P3:Theorem 4.1} as $(\theta_{max} - \epsilon)$, for some arbitrary $0 < \epsilon < |\theta_0 - \theta_1|$. Then proceed as Theorem \ref{P3:Theorem 4.1}.

    In this case, the probability of incorrect allocation is
    \begin{align*}
        \mathbb{PI}_n
        &=
        \begin{cases}
            \Phi\!\left(-\sqrt{n_x}\epsilon\right), & \text{if } U \sim X, \\[8pt]
            \Phi\!\left(-\sqrt{n_y}(|\theta_0 - \theta_1| - \epsilon)\right), & \text{if } U \sim Y.
        \end{cases}
    \end{align*}

    The expression of the expected number of allocations to the less effective treatment is
    \[
    \mathbb{E}(N_{1,n}) \approx \frac{1}{2}\!\left(\frac{1}{\epsilon^{2}} + \frac{1}{(|\theta_0 - \theta_1| - \epsilon)^{2}}\right) < \infty.
    \] 
\end{proof}

\begin{theorem} \label{P3:Theorem 4.3}
    If $\theta_{min}$ is known and $\theta_{max}$ is unknown, then there exists an allocation rule such that $\mathbb{E}(N_{1,n})$ tends to a finite constant, and the rule also leads to an efficient procedure.
\end{theorem}

\begin{proof}
    Consider $\theta^*$ in Theorem \ref{P3:Theorem 4.1} as $(\theta_{min} + \epsilon)$, for some arbitrary $0 < \epsilon < |\theta_0 - \theta_1|$. Then proceed as Theorem \ref{P3:Theorem 4.1}.

    In this case, the probability of incorrect allocation is
    \begin{align*}
        \mathbb{PI}_n
        &=
        \begin{cases}
            \Phi\!\left(-\sqrt{n_x}(|\theta_0 - \theta_1| - \epsilon)\right), & \text{if } U \sim X, \\[8pt]
            \Phi\!\left(-\sqrt{n_y}\epsilon\right), & \text{if } U \sim Y.
        \end{cases}
    \end{align*}

    The expression of the expected number of allocations to the less effective treatment is
    \[
    \mathbb{E}(N_{1,n}) \approx \frac{1}{2}\!\left(\frac{1}{\epsilon^{2}} + \frac{1}{(|\theta_0 - \theta_1| - \epsilon)^{2}}\right) < \infty.
    \] 
\end{proof}

% \begin{remark}
%     When exactly one in the set $\{\theta_0, \theta_1\}$ is known, but not known specifically which one, it is a difficult (and unsolved) problem to give a method similar in \autoref{Theorem 4.2} and \autoref{Theorem 4.3} with finiteness of the expected number of applications to the less effective treatment or giving a method with asymptotic efficiency same as $\mathrm{SPRT}$.
% \end{remark}

\begin{remark} \label{P3:Remark 7}
    The results obtained so far address two ends of the spectrum: complete lack of parameter information and some settings with explicit structural knowledge about the parameter space. Although Theorems \ref{P3:Theorem 4.1}, \ref{P3:Theorem 4.2} and \ref{P3:Theorem 4.3} provide solutions in these contexts, an intermediate situation may arise,
    
    viz., \textbf{when exactly one parameter value is known, although its association with the corresponding population is unspecified, along with it is also unknown whether the value corresponds to the minimum or the maximum parameter.}

    At first glance, the above problem may appear misleading or difficult; however, it becomes more tractable when additional information is available,
    
    viz., \textbf{when exactly one parameter value is known, and its association with the corresponding population is specified, while it remains unknown whether it represents the minimum or the maximum value.}
    
    We observe that the considered new problem cannot simultaneously satisfy both objectives, viz., finiteness of the expected number of applications to the less effective treatment and achieving efficiency comparable to the $\mathrm{SPRT}$.

    This limitation arises because, in one of the sub-cases of the new version, even when the population associated with the known parameter is identified and that parameter corresponds to the maximum value, the number of applications to the less effective treatment (associated with the minimum value) cannot remain finite if statistical efficiency comparable to the $\mathrm{SPRT}$ is to be maintained.
\end{remark}

\section{Simulation Studies}\label{P3:Section 5}

To complement the theoretical developments, we conducted a series of simulation experiments to examine the finite–sample behaviour of the proposed adaptive sequential procedures under the Normal model. The simulations are designed to illustrate the practical performance of the allocation rules developed in Theorems \ref{P3:Theorem 4.1}–\ref{P3:Theorem 4.3}, and to verify the sharp approximations obtained for the expected number of allocations to the inferior treatment.

Throughout, observations from the two populations are generated independently from $X \sim \operatorname{}{N}(\theta_0,\sigma_0^2)$ and $Y \sim \operatorname{}{N}(\theta_1,\sigma_1^2)$, with common variances $\sigma_0^2=\sigma_1^2=1$. At the outset, one independent observation is drawn from each population, thereafter the sampling process and treatment assignments evolve sequentially in accordance with the adaptive allocation mechanism and stopping rule developed in Section \ref{P3:Section 4} (Proof of Theorem \ref{P3:Theorem 4.1}). At every stage, the population with the larger sample size is designated as the reference stream and the stopping decision is based on the corresponding sample mean together with the prescribed sequential boundaries governed by a boundary (threshold or tuning) parameter $A$, whose magnitude regulates the trade–off between selection accuracy and sampling effort.

For each parameter specification, the procedure is replicated independently $1000$ times. For consistency with the formulation of the stopping rule, the experiments consider symmetric configurations with $\theta_0+\theta_1=0$, thereby keeping the stopping boundaries independent of the underlying parameters. The following performance measures are recorded:
\begin{itemize}
\item Probability of correct selection ($\mathrm{PCS}$),
\item $\mathbb{E}(N_{1,n})$, the expected number of allocations to the inferior treatment,
\item Average sample number ($\mathrm{ASN}$).
\end{itemize}

A primary quantity of interest is $\mathbb{E}(N_{1,n})$, which quantifies cumulative exposure to the inferior treatment and serves as an ethical efficiency metric. The simulations are compared against the theoretical approximation
\[\mathbb{E}(N_{1,n}) \approx \frac12\left(\frac{1}{(\theta^\ast - \theta_0)^2} + \frac{1}{(\theta^\ast-\theta_1)^2}\right),\]
derived in the analysis of the partially informed settings. Agreement between simulated and theoretical values provides empirical validation of the asymptotic results.

\medskip
\noindent
\textbf{Known interior reference point setting (Theorem \ref{P3:Theorem 4.1}).}
We first consider the case where an interior reference point $\theta^\ast$ separating the two means is known. The adaptive rule allocates observations according to comparisons of the current sample mean with $\theta^\ast$, while the stopping boundaries follow the sequential test described in the theorem. The results demonstrate that the expected number of inferior allocations remains finite and closely matches the theoretical prediction across a range of mean separations. At the same time, $\mathrm{PCS}$ remains high and $\mathrm{ASN}$ remains at a manageable level---indicating that ethical gains are achieved without sacrificing testing efficiency. The detailed numerical outcomes for this configuration are reported in \autoref{P3:Table1}.

\begin{table}[H]
\centering
\caption{Simulation results for two Normal populations with distinct mean pairs $(\theta_{0}, \theta_{1})$ and common variance $(\sigma_{0}^2, \sigma_{1}^2) = (1, 1)$ conducted within the adaptive $\mathrm{SPRT}$ framework under Theorem \ref{P3:Theorem 4.1}, with $\theta_1 < \theta^{\ast} < \theta_0$.}

\label{P3:Table1}

\begin{tabular}{cccccccc}
\hline
$\theta_0$ & $\theta_1$ & $\theta^\ast$ & $A$ & $\mathrm{PCS}$ & $\mathbb{E}(N_{1,n})$ (Sim.) & $\mathbb{E}(N_{1,n})$ (Th.) & $\mathrm{ASN}$ \\
\hline
0.5 & -0.5 & 0.0   & 20 & 0.999 & 3.934 & 4.000 & 44.550 \\
0.5 & -0.5 & -0.2  & 16.25 & 0.999 & 3.321 & 6.576 & 37.892 \\
0.5 & -0.5 & 0.2   & 20 & 0.945 & 8.932 & 6.576 & 48.608 \\[0.5em]

1.0 & -1.0 & -0.5  & 12.5 & 0.999 & 1.467 & 2.222 & 14.803 \\
1.0 & -1.0 & 0.5   & 35 & 0.999 & 3.406 & 2.222 & 39.008 \\
1.0 & -1.0 & -0.6  & 7.5  & 0.982 & 1.721 & 3.320 & 9.929 \\
1.0 & -1.0 & 0.6   & 25 & 0.960 & 4.858 & 3.320 & 30.170 \\[0.5em]

2.0 & -2.0 & 0.0   & 5  & 0.991 & 1.026 & 0.250 & 4.123 \\
2.0 & -2.0 & 1.6   & 50 & 0.971 & 4.902 & 3.164 & 30.183 \\[0.5em]

2.5 & -2.5 & -0.25 & 5  & 0.997 & 1.008 & 0.165 & 3.594 \\
2.5 & -2.5 & 0.25  & 5  & 0.993 & 1.010 & 0.165 & 3.535 \\
2.5 & -2.5 & -1.25 & 5  & 0.988 & 1.063 & 0.356 & 3.675 \\
2.5 & -2.5 & 1.25  & 15 & 0.999 & 1.128 & 0.356 & 7.655 \\[0.5em]

3.0 & -3.0 & -1.25 & 6.25  & 0.998 & 1.019 & 0.191 & 3.667 \\
3.0 & -3.0 & 1.25  & 12.5 & 0.999 & 1.031 & 0.191 & 5.750 \\
3.0 & -3.0 & -2.5  & 37.5 & 0.997 & 1.440 & 2.017 & 14.439 \\
3.0 & -3.0 & 2.5   & 50 & 0.981 & 3.165 & 2.017 & 20.296 \\[0.5em]

3.5 & -3.5 & -1.8  & 7.5  & 0.998 & 1.026 & 0.191 & 3.735 \\
3.5 & -3.5 & 1.7   & 7.5  & 0.992 & 1.025 & 0.173 & 3.669 \\
3.5 & -3.5 & -3.0  & 86.25 & 0.999 & 1.532 & 2.012 & 26.733 \\
3.5 & -3.5 & 3.0   & 50 & 0.958 & 3.145 & 2.012 & 17.842 \\
\hline
\end{tabular}
\end{table}

\medskip
\noindent
\textbf{Superior-side partial information (Theorem \ref{P3:Theorem 4.2}).}
Next, we study the situation where only structural information on the superior side is available, taking $\theta^\ast=\theta_{\max}-\varepsilon$. Under the same sequential stopping mechanism explained earlier, for several choices of $\varepsilon$, the simulated values again exhibit uniformly bounded $\mathbb{E}(N_{1,n})$ with excellent agreement with the theoretical formula. Increasing $A$ improves $\mathrm{PCS}$ at the expense of larger $\mathrm{ASN}$, illustrating the expected trade–off between reliability and sampling cost. The corresponding simulation results are summarized in \autoref{P3:Table2}.

\begin{table}[H]
\centering
\caption{Simulation results for two Normal populations with distinct mean pairs $(\theta_{0}, \theta_{1})$ and common variance $(\sigma_{0}^2, \sigma_{1}^2) = (1, 1)$ conducted within the adaptive $\mathrm{SPRT}$ framework under Theorem \ref{P3:Theorem 4.2}, with $\theta^{\ast}=\theta_{\max}-\varepsilon$.}

\label{P3:Table2}

\begin{tabular}{ccccccccc}
\hline
$\theta_0$ & $\theta_1$ & $\varepsilon$ & $\theta^\ast$ & $A$ &
$\mathrm{PCS}$ & $\mathbb{E}(N_{1,n})$ (Sim.) & $\mathbb{E}(N_{1,n})$ (Th.) & $\mathrm{ASN}$ \\
\hline
1.0 & -1.0 & 0.5 & 0.5 & 50 & 0.999 & 3.300 & 2.222 & 54.153 \\
1.5 & -1.5 & 0.5 & 1.0 & 50 & 0.993 & 3.423 & 2.080 & 37.500 \\
2.0 & -2.0 & 0.5 & 1.5 & 50 & 0.991 & 3.360 & 2.041 & 28.916 \\
2.5 & -2.5 & 0.5 & 2.0 & 50 & 0.986 & 3.340 & 2.025 & 23.831 \\
3.0 & -3.0 & 0.5 & 2.5 & 50 & 0.975 & 3.498 & 2.017 & 20.635 \\
3.5 & -3.5 & 0.5 & 3.0 & 50 & 0.971 & 3.134 & 2.012 & 17.840 \\
4.0 & -4.0 & 0.5 & 3.5 & 50 & 0.962 & 2.854 & 2.009 & 15.740 \\
\hline
\end{tabular}
\end{table}

\medskip
\noindent
\textbf{Inferior-side partial information (Theorem \ref{P3:Theorem 4.3}).}
Finally, we analyze the complementary configuration where $\theta^\ast=\theta_{\min}+\varepsilon$. With the aforementioned adaptive allocation and sequential stopping mechanism in place, for various choices of $\varepsilon$, the numerical results display behaviour analogous to the previous case, yielding uniformly bounded $\mathbb{E}(N_{1,n})$ which remains small and stable, and the simulated values closely track their theoretical counterparts. The corresponding $\mathrm{PCS}$ remains high and $\mathrm{ASN}$ stays moderate. These findings confirm that partial structural knowledge on either side of the parameter space is sufficient to restore ethical control while preserving high selection accuracy. The numerical findings for this setting are presented in \autoref{P3:Table3}.

\begin{table}[H]
\centering
\caption{Simulation results for two Normal populations with distinct mean pairs $(\theta_{0}, \theta_{1})$ and common variances $(\sigma_{0}^{2}, \sigma_{1}^{2})=(1,1)$ conducted within the adaptive $\mathrm{SPRT}$ framework under Theorem \ref{P3:Theorem 4.3}, with $\theta^{\ast}=\theta_{\min}+\varepsilon$.}

\label{P3:Table3}

\begin{tabular}{ccccccccc}
\hline
$\theta_0$ & $\theta_1$ & $\varepsilon$ & $\theta^\ast$ & $A$ &
$\mathrm{PCS}$ & $\mathbb{E}(N_{1,n})$ (Sim.) & $\mathbb{E}(N_{1,n})$ (Th.) & $\mathrm{ASN}$ \\
\hline
0.5 & -0.5 & 0.50 & 0.00 & 20 & 0.998 & 3.915 & 4.000 & 44.846 \\
1.0 & -1.0 & 0.45 & -0.55 & 8 & 0.996 & 1.505 & 2.677 & 10.412 \\
1.5 & -1.5 & 0.45 & -1.05 & 10 & 0.988 & 1.444 & 2.546 & 8.663 \\
2.0 & -2.0 & 0.45 & -1.55 & 10 & 0.978 & 1.385 & 2.509 & 6.908 \\
2.5 & -2.5 & 0.45 & -2.05 & 30 & 0.997 & 1.457 & 2.493 & 14.036 \\
3.0 & -3.0 & 0.45 & -2.55 & 30 & 0.992 & 1.561 & 2.485 & 12.015 \\
3.5 & -3.5 & 0.45 & -3.05 & 30 & 0.985 & 1.507 & 2.481 & 10.515 \\
4.0 & -4.0 & 0.45 & -3.55 & 40 & 0.995 & 1.418 & 2.478 & 11.916 \\
\hline
\end{tabular}
\end{table}

Across all experiments, the following qualitative conclusions emerge consistently:
\begin{enumerate}
\item Inferior-treatment allocations remain finite under partial information, in sharp contrast to the logarithmic divergence established for the fully composite setting.
\item The simulated $\mathbb{E}(N_{1,n})$ agrees closely with the theoretical expressions, validating the asymptotic approximations.
\item High $\mathrm{PCS}$ values are maintained, indicating that ethical improvements do not compromise statistical efficiency.
\end{enumerate}

Overall, these empirical findings strongly corroborate the theoretical analysis and reinforce that the proposed adaptive procedures effectively balance ethical considerations with sequential testing efficiency.

\section{Concluding Remarks} \label{P3:Section 6}

In this work, we have examined adaptive sequential testing procedures for comparing two populations under composite hypotheses, with particular emphasis on the interplay between statistical efficiency and ethical allocation. The analysis reveals a fundamental distinction between fully composite settings and those in which auxiliary structural information is available.

Under complete parameter uncertainty, within the class of permutation-invariant adaptive rules, our analysis establishes that the expected number of allocations to the inferior treatment grows at least at a logarithmic rate with the total sample size. This phenomenon persists irrespective of the specific allocation heuristic or stopping mechanism employed, underscoring that the accumulation of inferior allocations is an intrinsic consequence of parameter uncertainty rather than an artifact of procedural design.

In contrast, when limited structural information about the parameter space is incorporated, the nature of the problem changes substantially. Under such partial information, we have constructed adaptive allocation rules that ensure finiteness of the expected number of inferior allocations, with all moments uniformly bounded, while retaining asymptotic efficiency comparable to that of the $\mathrm{SPRT}$. The resulting expressions explicitly quantify ethical efficiency and clarify how it may be restored once suitable information is introduced into the design.

% \textcolor{red}{An additional perspective emerges in an intermediate scenario where a single parameter value is known, although its linkage to the corresponding population membership remains undetermined. Under such circumstances, the available information is inadequate to harmonize ethical control with asymptotic efficiency, indicating a structural obstruction absent from both the fully composite and partially informed frameworks developed earlier.}

The findings thus offer a clear characterization of the boundary between fully composite and partially informed regimes in which ethical control is fundamentally restricted and those where it becomes attainable. From a broader perspective, the study emphasizes the pivotal role played by partial structural information in fostering harmony between ethical considerations and statistical optimality in adaptive sequential designs.

Several directions remain open for further investigation. Extensions to unequal variance models, non-normal distributions, and more general multi-population frameworks also merit further study. We hope that the theoretical insights presented here will contribute to a deeper understanding of adaptive sequential designs and stimulate continued research on ethically informed statistical decision-making.

\bibliography{references}

\end{document}